\documentclass[12pt,english,a4paper]{smfart}

\usepackage[T1]{fontenc}
\usepackage{lmodern}
\usepackage{smfthm}
\usepackage[headings]{fullpage}

\newcommand{\Id}{\mathbf{1}}
\newcommand{\LA}{\operatorname{LA}}
\newcommand{\LP}{\operatorname{LP}}
\newcommand{\Qp}{\mathbf{Q}_p}
\newcommand{\Cp}{\mathbf{C}_p}
\newcommand{\Zp}{\mathbf{Z}_p}

\newcommand{\RR}{\mathbf{R}}
\newcommand{\QQ}{\mathbf{Q}}
\newcommand{\eps}{\varepsilon}
\newcommand{\OO}{\mathcal{O}}
\newcommand{\MM}{\mathfrak{m}}
\newcommand{\bigO}{\mathrm{O}}
\newcommand{\val}{\operatorname{val}}
\newcommand{\vp}{\val_p}
\newcommand{\rhobar}{\overline{\rho}}
\newcommand{\Hom}{\operatorname{Hom}}
\newcommand{\card}{\operatorname{card}}
\newcommand{\dcroc}[1]{[\![ #1 ]\!]}
\newcommand{\LT}{\operatorname{LT}}
\newcommand{\ST}{\operatorname{ST}}
\newcommand{\Gm}{\mathbf{G}_\mathrm{m}}
\renewcommand{\phi}{\varphi} 
\newcommand{\id}{\operatorname{id}}

\NumberTheoremsIn{section}

\author{Laurent Berger}
\address{UMPA ENS de Lyon \\
UMR 5669 du CNRS}
\email{laurent.berger@ens-lyon.fr}
\urladdr{perso.ens-lyon.fr/laurent.berger/}

\title[$p$-adic Fourier theory and differentiable functions]{$p$-adic Fourier theory and \\ differentiable functions}

\begin{document}

\begin{abstract}
Let $F$ be a finite extension of $\mathbf{Q}_p$ of degree $d$. We extend Schneider and Teitelbaum's $p$-adic Fourier expansion of locally $F$-analytic functions to $F$-differentiable functions. For $r\geq d-1$, every $C_F^r$ function admits a canonical expansion, and this expansion converges in $C_F^{r-d+1}$. We prove the continuity and injectivity of the associated maps. We also fix a mistake in the literature concerning these expansions.
\end{abstract}

\date{\today}

\thanks{The author's research was partially supported by the ANR grant ANR-25-CE40-4664}

\maketitle

\tableofcontents

\setlength{\baselineskip}{18pt}

\section{Introduction}

\subsection{Mahler expansions}\label{zpm}
Let $c^0(\Cp)$ denote the set of sequences $a=\{a_n\}_{n \geq 0}$ such that $a_n \in \Cp$ and $a_n \to 0$. If $a \in c^0(\Cp)$, one can define a continuous function $f : \Zp \to \Cp$ by $f(x) = \sum_{n \geq 0} a_n \binom{x}{n}$. By Mahler's theorem, this gives rise to an isometric isomorphism $c^0(\Cp) \to C^0(\Zp,\Cp)$. In addition, by a theorem of Amice (page 162 of \cite{A64}), a continuous function $f(x) = \sum_{n \geq 0} a_n \binom{x}{n}$ is locally analytic if and only if $a \in c^0(\Cp)$ is such that there exists $r>1$ satisfying $|a_n| \cdot r^n \to 0$. Amice's theorem can be extended to $C^r$ functions on $\Zp$. If $r \in \RR_{\geq 0}$, we have a notion of $C^r$ function on $\Zp$ (see for instance \S I.5 of \cite{C10}) and a Banach space norm on $C^r(\Zp,\Cp)$. A continuous function $f(x) = \sum_{n \geq 0} a_n \binom{x}{n}$ is then $C^r$ if and only if $|a_n| \cdot (n+1)^r \to 0$. Let $c^r(\Cp)$ denote the set of sequences $a=\{a_n\}_{n \geq 0}$ such that $|a_n| (n+1)^r \to 0$, with the norm $\|a\|_r = \sup_{n \geq 0} |a_n| (n+1)^r$. The resulting map from $c^r(\Cp) \to C^r(\Zp,\Cp)$ is then a topological isomorphism (see Theorem I.5.17 of \cite{C10}). The goal of this paper is to explain what happens when one replaces $\Zp$ by $\OO_F$ where $F$ is a finite extension of $\Qp$.

\subsection{$p$-adic Fourier theory}
Let $d=[F:\Qp]$, let $e$ be the ramification index of $F$, let $\pi$ be a uniformizer of $\OO_F$, and let $q = p^f = \card \OO_F/\pi$. Let $\LT$ be the Lubin--Tate formal $\OO_F$-module attached to $\pi$, let $X$ be a coordinate on $\LT$ and let $\log_{\LT}(X)$ be the logarithm of $\LT$.
Recall (see \S 3 and \S 4 of \cite{ST01} for what follows) that $\Hom_{\OO_{\Cp}} (\LT,\Gm)$ is a free $\OO_F$-module of rank $1$. Choosing a generator of this module gives a power series $G(X) \in X \cdot \OO_{\Cp}\dcroc{X}$ such that $G(X) = \Omega \cdot X + \cdots$, where $\Omega \in \OO_{\Cp}$ with $\vp(\Omega) = 1/(p-1)-1/e(q-1)$. In particular, $1 + G(X) = \exp(\Omega \cdot \log_{\LT}(X)) = \sum_{n \geq 0} P_n^{\LT}(\Omega) X^n$ where $P_n^{\LT}(Y) \in F[Y]$ is a polynomial of degree $n$ such that $P_n^{\LT}(\Omega \cdot \OO_F) \subset \OO_{\Cp}$. From now on, we write $P_n$ for the function $[a \mapsto P_n^{\LT}(a \Omega)] \in C^0(\OO_F,\Cp)$.

When $F=\Qp$ and $\LT=\Gm$, we can take $\Omega=1$, and $P_n(x) = \binom{x}{n}$. 

One of the main results of $p$-adic Fourier theory is the following theorem of Schneider and Teitelbaum (Proposition 4.5 and Theorem 4.7 of \cite{ST01}, see also Corollary 2.4 of \cite{C16}). It is a generalization to $F$ of Amice's theorem on locally analytic functions. We write $\LA$ for the space of locally $F$-analytic functions $\OO_F \to \Cp$.

\begin{enonce*}{Theorem}
If $\{a_n\}_{n \geq 0} \in c^0(\Cp)$ is such that there exists $r>1$ satisfying $|a_n| \cdot r^n \to 0$, then $\sum_{n \geq 0} a_n P_n$ is in $\LA$.
Conversely, every element of $\LA$ has a unique such expansion.
\end{enonce*}

If $f \in \LA$ and $f = \sum_{n \geq 0} a_n P_n$ as above, we will refer to $\sum_{n \geq 0} a_n P_n$ as the Schneider--Teitelbaum expansion of $f$ and define $A_{\ST} : \LA \to c^0(\Cp)$ by $A_{\ST}(f) = \{a_n\}_{n \geq 0}$.

\subsection{Differentiable functions}
For $r \in \RR_{\geq 0}$, let $c_F^r(\Cp)$ denote the set of sequences $a=\{a_n\}_{n \geq 0}$ such that $|a_n| (n+1)^{r/d} \to 0$. If $a \in c_F^r(\Cp)$, let $\|a\|_r = \sup_{n \geq 0} |a_n| (n+1)^{r/d}$. The space $c_F^r(\Cp)$ is complete for this norm. In \S 2.1 of \cite{DI13}, De Ieso defines a space $C^r(\OO_F,\Cp)$ and a norm $\| \cdot \|_{C^r}$ for which it is complete. If $f \in C^r(\OO_F,\Cp)$, we say that $f$ is in $C^r_F(\OO_F,\Cp)$ if $f$ is $C^{r,\id}$ in the sense of Definition 2.11 of \cite{DI13}. A function in $C^r(\OO_F,\Cp)$ is in $C^r_F(\OO_F,\Cp)$ if and only if it satisfies some Cauchy--Riemann equations analogous to the ``$F$-analyticity'' condition. The space $C^r_F(\OO_F,\Cp)$ is a closed subspace of $C^r(\OO_F,\Cp)$ (\S 3.3 of \cite{DI13}). 

Note that De Ieso uses a different normalization for his norms in \cite{DI13}. We normalize by $|p|=p^{-1}$ throughout this paper. In addition, he assumes that $r \in \QQ$ and that the coefficient field $E$ is a finite extension of $\Qp$. The results of \cite{DI13} that we apply do not use these assumptions.

\subsection{Main result}
The main result of this paper is Theorem A below. Note that locally $F$-analytic functions are dense in $C^r_F(\OO_F,\Cp)$.

\begin{enonce*}{Theorem A}
If $r \geq 0$ and $a \in c^r_F(\Cp)$, the series $\sum_{n \geq 0} a_n P_n$ converges in $C^r_F(\OO_F,\Cp)$ and this gives rise to a continuous map $S_r : c^r_F(\Cp) \to C^r_F(\OO_F,\Cp)$.

Moreover, if $r \geq d-1$ and $s = r-d+1$, there is a continuous map $A_r : C^r_F(\OO_F,\Cp) \to c^s_F(\Cp)$, and the following properties hold.
\begin{enumerate}
\item The maps $S_r$ and $A_r$ are injective.
\item If $f \in \LA$, then $A_r(f) = A_{\ST}(f)$, and $A_r$ extends $A_{\ST}$ by continuity to $C^r_F(\OO_F,\Cp)$. 
\item If $f \in C^r_F(\OO_F,\Cp)$ and $a=A_r(f)$, then $\sum_{n \geq 0} a_n P_n$ converges to $f$ in $C^s_F(\OO_F,\Cp)$.
\item The composition $A_r \circ S_r$ is the inclusion $c^r_F(\Cp) \subset c^s_F(\Cp)$.
\end{enumerate}
\end{enonce*}

The proof of Theorem A is based on the results of \cite{DI13} and \cite{BK16}. We use their estimates to approximate differentiable functions by locally analytic functions, using Taylor approximations. This allows us to extend Schneider and Teitelbaum's theorem above by continuity.

Note that if $r=0$, the map $S_0 : c^0_F(\Cp) \to C^0(\OO_F,\Cp)$ is surjective, but is not injective if $F \neq \Qp$ (Theorem 2.1.5  and Proposition 2.1.6 of \cite{B25}). Finally, the Corollary below shows why we take $s=r-d+1$.

\subsection{Comparison with Nagel's results}
Theorem 5.1 of \cite{N18} claims that the map $S_r : c^r_F(\Cp) \to C^r_F(\OO_F,\Cp)$ is a topological isomorphism for $r \geq d$. However, this is incorrect if $F \neq \Qp$. Indeed, we have the following computation. Fix a Lubin--Tate coordinate such that $[\pi](X) = \pi X + X^q$. For $n \geq 1$, let $f_n = \Id_{\pi^n \OO_F}$ and let $A_{\ST}(f_n) = \{a_{k,n}\}_{k \geq 0}$ be the coefficients of the Schneider--Teitelbaum expansion $f_n = \sum_{k \geq 0} a_{k,n} P_k$.

\begin{enonce*}{Proposition B}
We have $\| f_n \|_{C^r} = p^{(n-1)r/e}$ and $|a_{q^n-1,n}| = |\pi/q|^n = p^{n(d-1)/e}$.
\end{enonce*}

\begin{enonce*}{Corollary}
If $s \geq 0$, then $\| A_{\ST}(f_n) \|_s \geq p^{n(s+d-1)/e}$. Hence if there is a constant $M$ such that $\| A_{\ST}(f_n) \|_s \leq M \cdot \| f_n \|_{C^r}$ for all $n \geq 1$, then $s \leq r-d+1$.

Proposition B implies that if $F \neq \Qp$ and $r \geq d-1$, then $S_r : c^r_F(\Cp) \to C^r_F(\OO_F,\Cp)$ cannot be surjective. It is injective, and if it was surjective, it would be a topological isomorphism by the open mapping theorem.
\end{enonce*}

Note that in \cite{N18}, Nagel uses a different definition for $C^r$ and $C^r_F$ functions. The equivalence of his definition (and of the corresponding norms) with De Ieso's is proved in Theorem 4.7 of \cite{N16} (see also Theorem 1.6 and Proposition 2.1 of \cite{N18}). For $\Id_{\pi^n \OO_F}$, the norm $\|{\Id_{\pi^n \OO_F}}\|_{C^r,\mathrm{Nagel}}$ can be computed directly and has the same value.

\subsection*{AI usage} 
The author wrote the paper and takes full responsibility for its contents. GPT-6 Astra was used throughout the preparation of this paper, including to develop and check mathematical arguments and to suggest improvements to the exposition.

\section{Taylor approximations}

Let $\alpha=|\pi| = p^{-1/e}$ (beware that in \cite{DI13}, the normalization is $|\pi|_{\mathrm{DI}} = q^{-1}$). Take $r \in \RR_{\geq 0}$ and let $m = \lfloor r \rfloor$. In \S 2.1 of \cite{DI13}, De Ieso defines the space $C^r(\OO_F,\Cp)$ and a norm $\| \cdot \|_{C^r}$ for which it is complete. If $f \in C^r(\OO_F,\Cp)$, we say that $f$ is in $C^r_F(\OO_F,\Cp)$ if $f$ is $C^{r,\id}$ in the sense of Definition 2.11 of \cite{DI13}.

If $h \geq 1$, let $\LA_h$ denote the space of functions on $\OO_F$ that are $F$-analytic on every closed ball $a +\pi^h \OO_F$. We can then write $g(a+\pi^h x) = \sum_{n \geq 0} c_n x^n$ for all $x \in \OO_F$ for some $c \in c^0(\Cp)$. We let $\|g\|_{a,h} = \max_{n \geq 0} |c_n|$. We then define $\|g\|_h = \sup_{a \in \OO_F} \| g \|_{a,h}$. This is a norm on $\LA_h$ for which it is complete. We have $\LA = \cup_{h \geq 1} \LA_h$.

\begin{prop}
\label{difflocan}
For all $h \geq 1$ and all $g \in \LA_h$, we have $\| g \|_{C^r} \leq \alpha^{-hr} \|g \|_h$.
\end{prop}

\begin{proof}
See Proposition 3.2 of \cite{DI13}.
\end{proof}

For $n \geq 0$, let $\LP_n$ denote the space of functions $\OO_F \to \Cp$ that are locally polynomial of degree $\leq n$.
Let $A_0=\{0\}$ and for all $h \geq 1$, let $A_h \supset A_{h-1}$ be a set of representatives of $\OO_F/\pi^h \OO_F$ as in \cite{DI13}. If $f \in C^r_F(\OO_F,\Cp)$ and $h \geq 1$, let $T_hf \in \LP_m$ be the function defined as follows: if $a \in A_h$ and $x \in a+\pi^h \OO_F$, let $T_hf(x) = \sum_{j=0}^m f^{(j)}(a)/j! \cdot (x-a)^j$. Let $g_1 = T_1f$ and $g_h = T_hf-T_{h-1}f$ for $h \geq 2$.

\begin{prop}
\label{diffexp}
There is a constant $C_r$ such that if $f \in C^r_F(\OO_F,\Cp)$ and $h \geq 1$, then $g_h \in \LA_h$ and
\begin{enumerate}
\item $\|g_h\|_h \leq C_r \cdot \alpha^{hr} \|f\|_{C^r}$ and $\|g_h\|_h \cdot \alpha^{-hr} \to 0$.
\item $f=\sum_{h \geq 1} g_h$ in $C^r_F(\OO_F,\Cp)$.
\item if $f \in \LP_m$ then $T_hf=f$ for $h$ large enough.
\end{enumerate}
\end{prop}

\begin{proof}
The proof of item (1) is a variant of the proof of Proposition 3.10 of \cite{DI13}.
Recall that $m = \lfloor r \rfloor$. Let $\eps_{f,m}(x,y) = f(x+y)-\sum_{j=0}^m f^{(j)}(x)/j! \cdot y^j$. For $h \geq 0$, let $C_{f,r}(h) = \alpha^{-hr} \sup_{x \in \OO_F, \ y \in \pi^h \OO_F} | \eps_{f,m}(x,y) |$. The fact that $f$ is $C^r_F$ and the definition of $\|{\cdot}\|_{C^r}$ imply (\S 2.1 of \cite{DI13}) that $C_{f,r}(h) \leq \|f\|_{C^r}$ and that $C_{f,r}(h) \to 0$ as $h \to +\infty$.

Take $h \geq 2$ and $b \in A_h$. Let $a \in A_{h-1}$ represent the class of $b$. The function $Q_b$ defined on $\OO_F$ by $Q_b(z) = g_h(b+\pi^hz)$ is polynomial of degree $\leq m$. We have $g_h(x) = \eps_{f,m}(a,x-a) - \eps_{f,m}(b,x-b)$ so that $|Q_b(z)| \leq \alpha^{(h-1)r} C_{f,r}(h-1)$. By Lagrange interpolation, the sup of the coefficients of the polynomial $Q_b$ is bounded by $|m!|^{-1} \max_{0 \leq i \leq m} |Q_b(i)|$. This implies that $\|g_h\|_h \leq C_r \cdot \alpha^{hr} \|f\|_{C^r}$ with $C_r = |m!|^{-1} \alpha^{-r}$. A similar computation shows that $\|g_1\|_1 \leq  \|f\|_{C^r}$ which finishes the proof of the first claim. The fact that $\|g_h\|_h \cdot \alpha^{-hr} \to 0$ follows from $C_{f,r}(h) \to 0$ as $h \to +\infty$. 

Item (2) follows from these computations, and is also proved in Proposition 3.10 of \cite{DI13}. Item (3) is straightforward.
\end{proof}

Note that item (2) implies that $\LP_m$ is dense in $C^r_F(\OO_F,\Cp)$.

\begin{prop}
\label{reste}
If $f \in \LA_{h_0}$, then $\| f - T_h f \|_h \leq \| f \|_{h_0} \cdot \alpha^{(h-h_0)(m+1)}$ if $h \geq h_0$.
\end{prop}

\begin{proof}
If $a \in A_h$, then $f(a+\pi^{h_0} x) = \sum_{n \geq 0} c_n x^n$ with $|c_n| \leq \|f\|_{h_0}$. This implies that $f(a+\pi^h y) = \sum_{n \geq 0} c_n \pi^{n(h-h_0)}y^n$ and that $(T_hf )(a +\pi^h y) =  \sum_{n = 0}^m c_n \pi^{n(h-h_0)}y^n$. Hence $\|f-T_hf\|_{a,h} \leq |\pi^{(m+1)(h-h_0)}| \cdot \|f\|_{h_0}$. This implies the claim.
\end{proof}

\section{Integral $p$-adic Fourier theory}

In this section, we prove various norm estimates, based on the results of \cite{BK16}. For $k \geq 0$, let $\rhobar(k) = \sup_{j \geq k} | j! / \Omega^j|$ as in \S 3 of \cite{BK16}. 

\begin{lemm}
\label{rbcs}
If $s \geq 0$, then $\rhobar(k) \cdot (k+1)^{s/d} \to 0$.
\end{lemm}

\begin{proof}
This follows from the fact that $\log_p(\rhobar(k)) = -k/e(q-1) + \bigO(\log(k))$.
\end{proof}

\begin{prop}
\label{estimpn}
If $h \geq 1$ and $n < q^h$, then $\|P_n\|_h \leq 1$. 
\end{prop}

\begin{proof}
This follows from (the end of the proof of) Proposition 4.5 of \cite{BK16}, applied to $N=h$, given that in the notation of ibid, $\underline{\rho}(0)=1$.
\end{proof}

\begin{prop}
\label{estim}
There is a constant $C$ such that for all $h \geq 1$ and $g  \in \LA_h$, if $a=A_{\ST}(g)$, then $|a_n| \leq C  |\pi/q|^h  \rhobar(\lfloor n/q^h \rfloor)  \|g\|_h$.
\end{prop}

\begin{proof}
This follows from (ii) of Theorem 4.7 of \cite{BK16}.
\end{proof}

\begin{prop}
\label{aincs}
If $s \geq 0$, there is a constant $D_s$ such that for all $h \geq 1$ and  $g  \in \LA_h$, we have $A_{\ST}(g) \in c^s_F(\Cp)$ and
\[ \|A_{\ST}(g)\|_s \leq D_s \alpha^{-h(s+d-1)} \|g\|_h. \]
\end{prop}

\begin{proof}
We have $A_{\ST}(g) \in c^s_F(\Cp)$ since the sequence converges exponentially to $0$. We now prove the bound. If $k=\lfloor n/q^h \rfloor$, then $n+1 \leq q^h(k+1)$. Proposition \ref{estim} gives us 
\[ |a_n| (n+1)^{s/d} \leq C |\pi/q|^h \rhobar(\lfloor n/q^h \rfloor) \|g\|_h (n+1)^{s/d} \leq D_s \alpha^{-h(s+d-1)} \|g\|_h, \]
with $D_s = C \cdot \sup_{k \geq 0} \rhobar(k) (k+1)^{s/d}$.
\end{proof}

\begin{lemm}
\label{pncr}
For all $r \geq 0$, we have $\|P_n\|_{C^r} \leq q^{r/d} (n+1)^{r/d}$.
\end{lemm}

\begin{proof}
Let $h \geq 1$ be the smallest integer such that $n<q^h$. We have $q^h \leq q(n+1)$ and by Proposition \ref{estimpn} and Proposition \ref{difflocan}, we have 
\[ \|P_n\|_{C^r} \leq \alpha^{-hr} = q^{hr/d} \leq q^{r/d} (n+1)^{r/d}. \qedhere \]
\end{proof}

\section{Proof of Theorem A}

We now prove Theorem A. Lemma \ref{pncr} implies that the map $S_r : c^r_F(\Cp) \to C^r_F(\OO_F,\Cp)$ given by $S_r(a) = \sum_{n \geq 0} a_n P_n$ is well-defined and continuous for all $r \geq 0$. Assume now that $r \geq d-1$ and let $s=r-d+1$.

\begin{prop}
\label{acont}
There is a constant $M$ depending only on $r$ such that if $f\in\LP_m$, then $\|A_{\ST}(f)\|_s \leq M \cdot \|f\|_{C^r}$.
\end{prop}

\begin{proof}
Since $f \in \LP_m$, we have $T_H f = f$ for $H$ large enough, so that $f=\sum_{h=1}^H g_h$. For each $h$, Proposition \ref{aincs} implies that $\|A_{\ST}(g_h)\|_s \leq D_s \alpha^{-h(s+d-1)} \|g_h\|_h$. Proposition \ref{diffexp} gives $\|g_h\|_h \leq C_r \cdot \alpha^{hr} \|f\|_{C^r}$ so that $\|A_{\ST}(g_h)\|_s \leq C_r D_s \|f\|_{C^r}$. This proves the claim with $M = C_r D_s$.
\end{proof}

This implies that $A_{\ST} : \LP_m \to c^s_F(\Cp)$ extends by continuity and density to a continuous map $A_r : C^r_F(\OO_F,\Cp) \to c^s_F(\Cp)$.

\begin{prop}
\label{arast}
If $f \in \LA$, then $A_r(f) = A_{\ST}(f)$.
\end{prop}

\begin{proof}
Suppose that $f \in \LA_{h_0}$. Proposition \ref{aincs} and the fact that $r = s+d-1$ imply that for $h \geq h_0$, we have $\|A_{\ST}(f-T_hf)\|_s \leq D_s \alpha^{-hr} \|f-T_h f\|_h$. 

Since $r<m+1$, Proposition \ref{reste} implies that $\alpha^{-hr} \|f-T_h f\|_h \to 0$. Hence $A_{\ST}(T_h f) \to A_{\ST}(f)$ in $c^s_F(\Cp)$. Since $T_hf \in \LP_m$ we have $A_{\ST}(T_h f)=A_r(T_h f)$. Proposition \ref{diffexp} and the continuity of $A_r$ imply that $A_r(T_h f) \to A_r(f)$, so $A_{\ST}(f) = A_r(f)$.
\end{proof}

\begin{proof}[Proof of Theorem A]
If $f \in \LA$, then $A_r(f) = A_{\ST}(f)$ and $S_s \circ A_r(f) =f$ by Schneider and Teitelbaum's Theorem. The map $S_s \circ A_r : C^r_F(\OO_F,\Cp) \to C^s_F(\OO_F,\Cp)$ is continuous, and is the identity on $\LA$. By continuity and density, it is the natural inclusion of $C^r_F(\OO_F,\Cp)$  into $C^s_F(\OO_F,\Cp)$. This proves item (3) of Theorem A, as well as the injectivity of $A_r$. Next, $A_r \circ S_r : c^r_F(\Cp) \to c^s_F(\Cp)$ is the identity on finitely supported sequences. By continuity and density, it is the natural inclusion of $c^r_F(\Cp)$ into $c^s_F(\Cp)$. This proves item (4) of Theorem A, as well as the injectivity of $S_r$.
\end{proof}

\section{Proof of Proposition B}

The first claim results from the definition of $\|{\cdot}\|_{C^r}$ (page 536 of \cite{DI13}) along with the fact that $f_n = \Id_{\pi^n \OO_F}$ is locally constant, so that $f_n^{(i)} = 0$ for all $i \geq 1$. This implies 
\[ \|{\Id_{\pi^n \OO_F}}\|_{C^r} = \max\left\{1, \sup_{x,y \neq 0 \in \OO_F} \frac{|f_n(x+y)-f_n(x)|}{|y|^r}\right\} = \frac{1}{|\pi|^{r(n-1)}}. \] 

We now prove the second claim. If $\omega \in \MM_{\Cp}$, let $\kappa_\omega : \OO_F \to \Cp$ be the character attached to $\omega$ as in \cite{ST01}. We have 
\[ \Id_{\pi^n \OO_F} = q^{-n} \sum_{[\pi^n](\omega)=0} \kappa_\omega = q^{-n}  \sum_{k \geq 0} P_k \sum_{[\pi^n](\omega)=0} \omega^k. \]
The claim is therefore equivalent to $|\sum_{[\pi^n](\omega)=0} \omega^{q^n-1}| = |\pi^n|$, which we now prove. Recall that $[\pi](X) = \pi X+X^q$. For $k \geq 0$, let $F_k(X) = [\pi^k](X)$, which is monic of degree $q^k$. We have $F_k'(X) = F_{k-1}'(X) ( \pi + q F_{k-1}(X)^{q-1})$ so by induction we get
\[ \pi^{-n} F_n'(X) = \prod_{i=0}^{n-1} \left( 1 + \frac{q}{\pi} F_i(X)^{q-1} \right) \in \OO_F[X]. \]
On the other hand,
\[  \frac{\pi^{-n} F'_n(X)}{F_n(X)}  = \pi^{-n} \sum_{[\pi^n](\omega)=0} \frac{1}{X-\omega} = \pi^{-n} \sum_{k \geq 0} X^{-k-1} \sum_{[\pi^n](\omega)=0} \omega^k. \]
The LHS has integral coefficients since $\pi^{-n} F_n'(X) \in \OO_F[X]$ and $F_n(X)$ is monic. Reducing mod $\pi$, the coefficient of $X^{-q^n}$ is $1$ on the LHS as $F_n(X) \equiv X^{q^n} \bmod{\pi}$ and $(\pi^{-n} F_n')(0)=1$. This implies that $\pi^{-n} \sum_{[\pi^n](\omega)=0} \omega^{q^n-1} \in 1+\pi\OO_F$.

\bibliographystyle{smfalpha}
\bibliography{PDIFF}
\end{document}